\documentclass[11pt,a4paper]{amsart}
\usepackage[a4paper,margin=27mm]{geometry}
\usepackage{amsmath,amssymb,mathtools}
\usepackage{xcolor}
\usepackage{xurl}
\usepackage[colorlinks=true,linkcolor=blue,citecolor=blue,urlcolor=blue]{hyperref}
\allowdisplaybreaks[2]
\numberwithin{equation}{section}

\newtheorem{theorem}{Theorem}[section]
\newtheorem{proposition}[theorem]{Proposition}
\newtheorem{corollary}[theorem]{Corollary}
\newtheorem{lemma}[theorem]{Lemma}
\theoremstyle{definition}

\theoremstyle{remark}

\newtheorem{assumption}[theorem]{Assumption}

\newcommand{\T}{\mathbb T}
\newcommand{\D}{\mathbb D}
\newcommand{\C}{\mathbb C}
\newcommand{\R}{\mathbb R}
\newcommand{\Htwo}{H^2(\D,\ \C^2)}
\newcommand{\eone}{\mathbf e_1}
\newcommand{\etwo}{\mathbf e_2}
\newcommand{\SU}{\mathrm{SU}}

\newcommand{\dd}{\,\mathrm d}
\newcommand{\op}{\mathrm{op}}
\newcommand{\cyl}{\mathrm{cyl}}

\title[Finite Toeplitz bounds for the DPW metric]
{Finite Toeplitz Bounds for the Metric in the DPW Method}
\author[I. Biswas]{Indranil Biswas}
\address{Department of Mathematics, Shiv Nadar University,
Dadri 201314, Uttar Pradesh, India}
\email{indranil.biswas@snu.edu.in}
\author[S. Guin]{Satyajit Guin}
\address{Department of Mathematics,
Indian Institute of Technology Kanpur, Kanpur 208016, India}
\email{sguin@iitk.ac.in}
\author[P. Kumar]{Pradip Kumar}
\address{Department of Mathematics, Shiv Nadar University,
Dadri 201314, Uttar Pradesh, India}
\email{pradip.kumar@snu.edu.in}
\author[S. R. R. Mohanty]{Sai Rasmi Ranjan Mohanty}
\address{Department of Mathematics,
Indian Institute of Technology Kanpur, Kanpur 208016, India}
\email{sairrm@iitk.ac.in}
\subjclass[2020]{Primary 53A10; Secondary 30H10, 47B35}
\keywords{constant mean curvature surface, DPW method, Iwasawa factorisation,
  Toeplitz operator, finite section}
\date{}

\begin{document}

\begin{abstract}
For a constant mean curvature (CMC) surface constructed by the DPW method, we define and express its Iwasawa metric factor $\rho^2$ as an entry of the inverse of a block Toeplitz operator. Finite truncations of this block Toeplitz operator give lower and upper bounds for $\rho^2$ which converge monotonically and give bounds for the induced metric.
\end{abstract}
\maketitle

\section{Introduction}
Dorfmeister--Pedit--Wu \cite{DPW1998} give a Weierstrass-type representation of constant mean curvature surfaces in terms of holomorphic data. Let  $D^*_\varepsilon \,=\, \{z \in \C : 0 \,<\, |z| \,<\, \varepsilon\}$ and for the spectral parameter $\lambda$, take 
$\D_R^* \,=\, \{\lambda \in \C : 0 \,<\, |\lambda| \,<\, R\}$ for some $R \,>\, 1$.
We write the DPW potential $\eta$ as a matrix-valued holomorphic $1$-form in $z$, with coefficient matrix $A_\eta$:
\begin{equation}\label{eq:potential-intro}
 \begin{gathered}
  A_\eta\colon D^*_\varepsilon\times\D_R^* \longrightarrow \mathfrak{sl}(2,\ \C),\\
  A_\eta(z,\ \lambda) \,=\,
  \begin{pmatrix}
   \alpha(z,\ \lambda)&\lambda^{-1}\beta(z,\ \lambda)\\
   \gamma(z,\ \lambda)&-\alpha(z,\ \lambda)
  \end{pmatrix},
  \qquad \eta(z,\ \lambda) \,=\, A_\eta(z,\ \lambda)\dd z.
 \end{gathered}
\end{equation}
Here $\alpha$, $\beta$, and $\gamma$ are holomorphic functions on
$D^*_\varepsilon\times\{\lambda \in \C : |\lambda| \,<\, R\}$.
Only the upper-right entry of $A_\eta$ can have a pole at $\lambda \,=\, 0$, and this pole is at most simple.
We write $q(z) \,=\, \beta(z,\ 0)$ for the coefficient of $\lambda^{-1}$ in that entry.

Let $p\colon \widetilde D^*_\varepsilon \to D^*_\varepsilon$ be the universal covering map. Choose a base point $z_* \in D^*_\varepsilon$ and a lift $\widetilde z_* \in \widetilde D^*_\varepsilon$ satisfying $p(\widetilde z_*) = z_*$. Given an initial loop $\Phi_*$ of determinant one, let $\Phi$ be the solution of $d\Phi = \Phi\,p^*\eta$ on $\widetilde D^*_\varepsilon$ with $\Phi(\widetilde z_*) = \Phi_*$.
Its Iwasawa factorization $\Phi \,=\, F B$ gives a factor $F$ taking values in $\mathrm{SU}(2)$ on $|\lambda| \,=\, 1$ and a factor $B$ that extends holomorphically to $|\lambda| \,<\, 1$.
The normalization makes $B(z,\ 0)$ upper triangular with diagonal entries $\rho$ and $\rho^{-1}$, where $\rho \,>\, 0$. For statements about the immersion or its induced metric, we assume that the initial loop $\Phi_*$ is smooth on $\mathbb T \,=\, \{\lambda \in \mathbb C : |\lambda| \,=\, 1\}$. 

The induced metric is determined by the potential $\eta$ and $B$. The relationship between the metric and potential is not very explicit, as Iwasawa factorization is involved.  In this article,  this relationship is made more explicit.   We call $\rho^2$ the \emph{Iwasawa metric factor}. Together, $q$ and $\rho^2$ determine the induced metric. We are able to recover $\rho^2$ directly from the integrated frame $\Phi$ using a Toeplitz operator.

\smallskip 

For each fixed \(z\),  define
\begin{equation}\label{eq:W-intro}
 W_z \,=\, \Phi(z,\ \cdot)^\dagger\Phi(z,\ \cdot)\quad\text{and}\quad
 T_{W_z} \,=\, P_+M_{W_z}|_{\Htwo}.
\end{equation}
Here $\dagger$ denotes the conjugate transpose, so $W_z$ is a positive definite $2\times2$ Hermitian matrix-valued function on $\T$. The operator $M_{W_z}$ acts on $L^2(\T,\ \C^2)$ by multiplication 
$$(M_{W_z}h)(\lambda)\ \,=\ \, W_z(\lambda)h(\lambda),$$
and $P_+$ denotes the orthogonal projection onto the Hardy space $\Htwo$. In the Fourier basis, $T_{W_z}$ is represented by the infinite Toeplitz matrix $(W_{j-k})_{j,\,k \,\geq\, 0}$, where $W_k$ are the $2\times2$ Fourier coefficients of $W_z$.

Since $\Phi(z,\ \cdot)^{-1}$ is bounded on $\mathbb T$, we have
$W_z \,\geq\, c_zI$, where
$c_z \,=\, \|\Phi(z,\ \cdot)^{-1}\|_{L^\infty(\mathbb T)}^{-2} \,>\, 0$.
Therefore, for every $h\, \in\, H^2(\mathbb D,\ \mathbb C^2)$,
$$\langle T_{W_z} h,\ h\rangle
 \,=\, \int_{\mathbb T}h^\dagger W_z h\,dm
 \,\geq\, c_z \|h\|^2.
$$
Hence $T_{W_z}$ is injective, and its image is a closed subset of $H^2(\mathbb D,\ \mathbb C^2)$. Since $T_{W_z}$ is
self-adjoint, its range has an orthogonal complement
$\ker T_{W_z} \,=\, \{0\}$. Therefore, $T_{W_z}$ is invertible and bounded.  Hence, we can define 
\begin{equation}\label{eq:R-intro}
 \mathcal R(z) \,=\, \langle T_{W_z}^{-1}\etwo,\ \etwo\rangle,\quad \text{where  }\etwo(\lambda) \,\equiv\, (0,\ 1)^t.
\end{equation}
The chosen normalisation gives $B(z,\ 0)$ with positive diagonal $(\rho,\ \rho^{-1})$. If $\Phi \,=\, FB$ is the Iwasawa factorization, then 
$W_z \,=\, \Phi^\dagger\Phi \,=\, B^\dagger F^\dagger F B \,=\, B^\dagger B$ on $\T$. Therefore, $W_z$ depends only on the positive factor $B$ and not on the (unknown) unitary factor $F$.  For $N \,\geq\, 0$, let $T^{(N)}_{W_z} \,=\, (W_{j-k})_{j,\,k \,=\, 0}^N$ and $Q_N$ be the top-left $2\times2$ block of $(T^{(N)}_{W_z})^{-1}$.
Define
$$L_N \,=\, (Q_N)_{22}\quad\text{and}\quad U_N \,=\, (Q_N^{-1})_{11}.
$$
We prove the following:
\begin{theorem}\label{thm:metric-intro}
Let $H \in \R\setminus\{0\}$, and suppose that the potential $\eta$ and frame $\Phi$ satisfy Assumption~\ref{ass:dpw-data}. Fix a point $z$ on the universal cover of $D^*_\varepsilon$ and evaluate all quantities below at this point. Then
$\rho^2 \,=\, \mathcal R$. If $\Phi_*$ is smooth on $\T$, the pulled back by the Sym--Bobenko map is
$$ds^2 \,=\, \frac{4}{H^2}|q|^2\mathcal{R}^2|dz|^2.$$
It is positive definite exactly where $q\neq0$.
For each integer $N \,\geq\, 0$,
$$L_N \,\leq\, \mathcal{R} \,\leq\, U_N,\quad
\text{where }
U_N \,=\, \frac{L_N}{\det Q_N} \text{ and  } \frac{U_N-L_N}{L_N} \,=\, \frac{1}{\det Q_N}-1.
$$
Moreover, the sequences $(L_N)_{N=0}^{\infty}$ and $(U_N)_{N=0}^{\infty}$ are respectively nondecreasing and nonincreasing, with
$L_N \to \mathcal{R}$ and $U_N \to \mathcal{R}$.
Also the sequence $(\det Q_N)_{N=0}^{\infty}$ is nondecreasing with $0 \,<\, \det Q_N \,\leq\, 1$ and $\det Q_N \to 1$ as $N \to \infty$.
\end{theorem}

\begin{corollary}\label{cor:adaptive}
Let $\eta$ and $\Phi$ be as in Assumption~\ref{ass:dpw-data}. Assume that $\Phi$ has unitary monodromy on $\T$, so that $W_z$ descends to $D^*_\varepsilon$.
Assume that $z \mapsto W_z$ is continuous on $D^*_\varepsilon$ in the uniform norm on $\T$. Fix $\delta \,>\, 0$ and define
\begin{equation}\label{eq:adaptive-order}
 N_\delta(z) \,=\,
 \min\{N \,\geq\, 0 :
 \det Q_N(z) \,\geq\, (1+\delta)^{-1}\}.
\end{equation}
Then $N_\delta(z)$ is finite for every $z \in D_\varepsilon^*$ and locally bounded on $D_\varepsilon^*$. With $\ell_\delta(z) \,=\, L_{N_\delta(z)}(z)$ and $u_\delta(z) \,=\, U_{N_\delta(z)}(z)$, the following hold.
  \begin{equation}\label{eq:adaptive-sandwich}
    \frac{\mathcal R(z)}{1+\delta} \,\leq\, \ell_\delta(z) \,\leq\, \mathcal R(z) \,\leq\, u_\delta(z) \,\leq\, (1+\delta)\mathcal R(z).
  \end{equation}
\end{corollary}

The purpose here is to extract the scalar relevant to the DPW metric and to obtain finite upper and lower bounds whose relative width is known exactly. We illustrate these bounds with the complete end of the cylinder and its perturbation. Also, we show an incomplete end from these bounds where the potential is defined by an exponential function with an essential singularity.


\section{The Iwasawa metric factor as a Toeplitz quantity}\label{sec:setup}
Write $\D \,=\, \{\lambda \in \C : |\lambda| \,<\, 1\}$ and $\T \,=\, \partial\D$.  We integrate on $\mathbb T$ using
$dm \,=\, d\theta/(2\pi)$, where $\lambda \,=\, e^{i\theta}$. Here the matrix norms are operator norms on
$\C^2$. For Hermitian $n\times n$ matrices $S$ and $S'$, we say $S \leq S'$ in the \textit{Loewner ordering} if
$v^\dagger Sv \leq v^\dagger S'v$ for every $v\in\C^n$.

\subsection{Standing assumptions and the DPW metric}

For $s\geq 0$, the Sobolev space $H^s(\T)$ consists of those $u \in  L^2(\T,\, dm)$ whose Fourier coefficients satisfy
$$\sum_{k \in \mathbb Z}(1+ k^2)^s|\widehat u(k)|^2 \ <\ \ \infty,\qquad
 \widehat u(k)=\int_{\T}u(\lambda)\lambda^{-k}\,dm(\lambda).
$$
The Hardy space $\Htwo$ consists of the holomorphic functions
$h(\lambda)=\sum_{k\geq 0}h_k\lambda^k$ on $\D$ with $h_k\in\C^2$ and
$\sum_{k\geq 0}\|h_k\|^2<\infty$. We identify each such function with its boundary
values in $L^2(\T,\ \C^2)$. For $E=\C$, $\C^2$, or $\C^{2\times 2}$, the Hardy
space $H^\infty(\D,\ E)$ consists of the bounded holomorphic functions from $\D$ to $E$.
We write $H^\infty$ when $E$ is clear from the context.

\begin{assumption}\label{ass:dpw-data}
\mbox{}
\begin{enumerate}
\item
The potential $\eta$ has the form \eqref{eq:potential-intro}. Its coefficients $\alpha,\ \beta,$ and $\gamma$ are holomorphic in $z$ and extend holomorphically to $|\lambda|<R$ for some $R>1$.
\item
Fix a lifted base point $\widetilde z_*\in\widetilde D^*_\varepsilon$ and an initial loop $\Phi_*$ with $\det\Phi_* \,=\, 1$. The frame $\Phi$ solves $d\Phi = \Phi\,p^*\eta$ on $\widetilde D^*_\varepsilon$ with $\Phi(\widetilde z_*,\ \lambda) \,=\, \Phi_*(\lambda)$.
\item
For some $s \,>\, \tfrac12$ and every $z$, the entries of $\Phi(z,\ \cdot)$ lie in $H^s(\T)$ and $\det\Phi(z,\ \lambda) \,=\, 1$ on $\T$.
\end{enumerate}
\end{assumption}

Since $\det\Phi \,=\, 1$, the entries of $\Phi^{-1}$ also lie in $H^s(\T)$.
For $s \,>\, \frac{1}{2}$, $H^s(\T)$ is an algebra and its Fourier series converge absolutely.
Thus $\Phi(z,\ \cdot)$ and its inverse are continuous on $\T$.

The Iwasawa decomposition gives the unique normalised factorisation
\begin{equation}\label{eq:iwasawa}
 \Phi \,=\, FB,\qquad F|_\T \in \Lambda\SU(2),\qquad
 B_0 \coloneqq B(z,\ 0) \,=\,
 \begin{pmatrix}\rho&\mu\\0&\rho^{-1}\end{pmatrix},
 \qquad \rho \,>\, 0\,.
\end{equation}
Both factors have determinant one. The entries of $B$ are holomorphic on $\D$
with boundary values in $H^s(\T)$ \cite[Theorem~8.1.1]{PressleySegal1986}, 
\cite[Theorem~2.2(i)]{DPW1998}.
Since $s \,>\, 1/2$ and $\det B \,=\, 1$, we have 
$$B,\ B^{-1} \in H^\infty(\D,\ \C^{2\times 2})\,. $$

Let $M_+(z)\,=\,\|\Phi(z,\ \cdot)\|_{L^\infty(\T)}$ and $M_-(z)\,=\,\|\Phi(z,\ \cdot)^{-1}\|_{L^\infty(\T)}$. Then
\begin{equation}\label{eq:W-coercive}
M_-(z)^{-2}I\,\leq\,W_z(\lambda)\,\leq\,M_+(z)^2I,\qquad\lambda\in\T.
\end{equation}
The bounds are uniform in $\lambda$ for fixed $z$. The constants $M_\pm(z)$ may grow without bound near the puncture.

Suppose now that $\Phi_*$ is smooth on $\T$. The coefficients of the frame equation are smooth in $\theta$ for $\lambda=e^{i\theta}$, so smooth dependence on parameters gives a smooth loop $\Phi(z,\cdot)$. Iwasawa factorisation in the smooth loop group then gives a smooth unitary factor $F(z,\cdot)$ \cite{DPW1998}.
For prescribed mean curvature $H\in\R\setminus\{0\}$, define the map $f$ from the universal cover of $D_\varepsilon^*$ to $\mathfrak{su}(2)\simeq\R^3$ by the Sym--Bobenko formula \cite[equation~(6)]{Traizet2020}
$$f(z) \,= \, -\frac{2i}{H}\,\partial_\lambda F(z,1)\,F(z,1)^{-1},$$
where $\partial_\lambda F(z,1) \,=\, (1/i)\,\partial_\theta F(z,e^{i\theta})|_{\theta=0}$.
For $H\,=\,1$, equation~(8) of \cite{Traizet2020} gives
$$\dd f\,=\,2i\rho^2F(z,\ 1)
\begin{pmatrix}
0 & q \dd z\\
\overline q\dd\overline z & 0
\end{pmatrix}
F(z,\ 1)^{-1}.$$
For a tangent vector $v$ at $z$, the Euclidean metric pulled back by $f$ satisfies
$\dd s^2(v,v) = \|\dd f(v)\|_{\R^3}^2$. On $\mathfrak{su}(2)$,
this squared norm equals the determinant. Set $a = q(z)\,\dd z(v)$.
Since conjugation by $F(z,1)$ preserves the determinant, for $H=1$ we obtain
$$\dd s^2(v,v)
 = \det\!\left(2i\rho^2
   \begin{pmatrix} 0 & a \\ 
   \overline a & 0 
   \end{pmatrix}\right)
 = 4\rho^4|a|^2
 = 4\rho^4|q(z)|^2|\dd z(v)|^2.$$
For general $H\neq 0$, the factor $1/H$ in the definition of $f$ multiplies the metric by $1/H^2$, giving
\begin{equation}\label{eq:metric}
 \dd s^2 = \frac{4}{H^2}\rho^4|q|^2|\dd z|^2.
\end{equation}

Thus $f$ is immersed at $z$ if and only if $q(z) \,\neq\, 0$.
Writing $ds^2 \,=\, \Omega^2|dz|^2$ gives the length conformal factor
$\Omega \,=\, (2/|H|)|q|\rho^2$. When $q \,\neq\, 0$, the local coordinate
$dw \,=\, (2/|H|)q\,dz$ gives $ds^2 \,=\, \rho^4|dw|^2$, with length conformal factor $\rho^2$.

Let $\tau$ be the positive generator of the deck group and write $\Phi(\tau z,\ \lambda)\,=\,M(\lambda)\Phi(z,\ \lambda)$. If $M$ is unitary on $\T$, then $W_{\tau z}\,=\,W_z$ and uniqueness in \eqref{eq:iwasawa} together give $\rho(\tau z)\,=\,\rho(z)$. Thus $W,\,\rho$, and the tensor in \eqref{eq:metric} descend to $D^*_\varepsilon$.
If also $M(1)=\pm I$ and $\partial_\theta M(e^{i\theta})\big|_{\theta=0}=0$, then the Sym--Bobenko map descends \cite[Section~3.4]{Traizet2020}.

\subsection{The Iwasawa factor and Toeplitz inversion}
\label{sec:toeplitz}
Fix $z$ and suppress it from the notation. On $H^2(\D,\ \C^2)$, we have the inner product $\langle h,\ g\rangle\,=\,\int_\T g^\dagger h\,dm\,=\,\sum_{k\geq 0}g_k^\dagger h_k$, where $h_k$ and $g_k$ are the Fourier coefficients. Let $E_0:H^2(\D,\ \C^2)\to\C^2$ be evaluation at zero. Its adjoint sends $x\in\C^2$ to the constant function $x$.

Let $h \in H^2(\D,\C^2)$ satisfy $h(0)=x$. Since $B \in H^\infty$,
the function $g=Bh$ lies in $H^2(\D,\C^2)$ and has constant
coefficient $g_0=B_0x$. Using $W=B^\dagger B$ on $\T$ and
Parseval's theorem \cite[Section~4.26]{Rudin1987} applied to the two components of $g$, we obtain
$$ \int_\T h^\dagger Wh\,\dd m
 = \|g\|_{H^2}^2
 = \|B_0x\|^2 + \sum_{k\geq 1}\|g_k\|^2
 \geq \|B_0x\|^2.
$$
For equality, take $h=B^{-1}B_0x$. Since $B^{-1}\in H^\infty$,
this function $h$ lies in $H^2(\D,\C^2)$, and  satisfies $h(0)=x$ and $Bh\equiv B_0x$. Thus, for every $x\in\C^2$,
\begin{equation}\label{eq:hardy-min}
 \min_{\substack{h\in\Htwo\\h(0)=x}}
 \int_\T h^\dagger Wh\,\dd m = \|B_0x\|^2.
\end{equation}

For $h \in H^2(\D,\ \C^2)$, the Toeplitz operator $T_W \,=\, P_+M_W|_{H^2(\D,\ \C^2)}$ satisfies
\begin{equation}\label{eq:W and T_W relation}
\langle T_W h,\ h\rangle \,=\, \int_{\mathbb T}h^\dagger W h\,dm.
\end{equation}
By \eqref{eq:W-coercive},
$$
 M_-^{-2}\|h\|^2 \,\leq\, \langle T_Wh,\ h\rangle \,\leq\, M_+^2\|h\|^2.
$$

Thus $T_W$ is positive, invertible, and $Q := E_0T_W^{-1}E_0^*$ is positive definite.
For every $x \in \C^2$,
$$
\min_{\substack{h \in H^2(\D,\ \C^2)\\h(0) \,=\, x}} \langle T_Wh,\ h\rangle \,=\, x^\dagger Q^{-1} x.
$$
The unique minimiser is $h \,=\, T_W^{-1}E_0^*Q^{-1}x$.
By \eqref{eq:hardy-min} and \eqref{eq:W and T_W relation}, $x^\dagger Q^{-1}x \,=\, \|B_0x\|^2$ for every $x$.
Hence $S \coloneqq B_0^\dagger B_0 \,=\, Q^{-1}$ and $\det Q \,=\, 1$ since $\det B_0 \,=\, 1$.
\begin{proposition}\label{prop:toeplitz}
Let $\eone \,=\, (1,\ 0)^t$ and $\etwo \,=\, (0,\ 1)^t$ be constant functions. Then
$$
 \rho^2
 \,=\, \inf_{u \in H^2(\D,\ \C^2)}\int_\T
       \|\Phi(\eone+\lambda u)\|^2\dd m\,\quad\text{and}\quad
 \rho^2 \,=\, \langle T_W^{-1}\etwo,\ \etwo\rangle \,=\, \mathcal{R}.\nonumber
$$
\end{proposition}
\begin{proof}
For $x \,=\, \eone$, the functions in \eqref{eq:hardy-min} have the form $h \,=\, \eone+\lambda u$ with $u \in H^2(\D,\ \C^2)$.
Since $h^\dagger W h \,=\, \|\Phi h\|^2$ and $B_0\eone \,=\, \rho\eone$, \eqref{eq:hardy-min} gives the first identity.
For the second, $\det S \,=\, 1$ and $S_{11} \,=\, \rho^2$ give
$$
\langle T_W^{-1}\etwo,\ \etwo\rangle \,=\, \langle T_W^{-1}E_0^*\etwo,\ E_0^*\etwo\rangle \,=\, \etwo^\dagger Q \etwo \,=\, (S^{-1})_{22} \,=\, \rho^2.
$$
The left-hand side is $\mathcal R$ by \eqref{eq:R-intro}.
\end{proof}

\section{Finite Toeplitz bounds and the choice of order}
\label{sec:finite}

In this section, we restrict the variational problems of Section~\ref{sec:setup} to the polynomials of degree at most $N$. This gives finite lower and upper bounds for the Iwasawa metric factor $\rho^2$. 
\subsection{Upper and lower bounds from polynomials}
For $N \,\geq\, 0$, let 
$$
\mathcal{P}_N := \{h \,=\, \sum_{k \,=\, 0}^N h_k\lambda^k : h_k \in \C^2\} \subset H^2(\D,\ \C^2).
$$
Identify $h \in \mathcal{P}_N$ with its coefficient vector $(h_0,\ \dots,\ h_N) \in \C^{2(N+1)}$. Let $J_N : \C^2 \to \mathcal{P}_N$ be the map that sends $x$ to the constant polynomial with value $x$. Then $J_Nx \,=\, (x,\ 0,\ \dots,\ 0)$ and $J_N^*h \,=\, h(0) \,=\, h_0$.
For $W(\lambda) \,=\, \sum_{k \in \mathbb Z}W_k\lambda^k$, define
$$
 T_W^{(N)} \,=\, (W_{j-k})_{j,\,k \,=\, 0}^N\quad\text{and}\quad
 Q_N \,=\, J_N^*(T_W^{(N)})^{-1}J_N.
$$
For $g,\,h \in \mathcal{P}_N$, integration on $\T$ gives
$$\int_{\T}g^\dagger Wh\,dm
  \,=\, \sum_{j,\,k \,=\, 0}^N g_j^\dagger W_{j-k}h_k \,=\, g^{\dagger}T_W^{(N)} h .
$$
As a compression of $T_W$, the matrix $T_W^{(N)}$ is Hermitian and positive definite. For $x \,\neq\, 0$,
$$
  x^\dagger Q_Nx \,=\, (J_Nx)^\dagger (T_W^{(N)})^{-1}(J_Nx) \,\geq\, M_+^{-2}|x|^2 \,>\, 0.
$$
Thus $Q_N$ is positive definite.

\begin{lemma}\label{lem:finite_variational_formulas}
\mbox{}
\begin{enumerate}
\item For every $x \in \C^2$,
$$
  \min_{h \in \mathcal{P}_N,\,h(0) \,=\, x}\int_{\T}h^\dagger Wh\,dm \,=\, x^\dagger Q_N^{-1}x,
$$
and the unique minimiser is $h \,=\, (T_W^{(N)})^{-1}J_NQ_N^{-1}x$.

\item For every $y \in \C^2\setminus\{0\}$,
$$
  \max_{0 \,\neq\, h \in \mathcal{P}_N}\frac{|y^\dagger h(0)|^2}{\int_{\T}h^\dagger Wh\,dm} \,=\, y^\dagger Q_Ny,
$$
and the maximum is attained at $h \,=\, (T_W^{(N)})^{-1}J_Ny$.
\end{enumerate}
\end{lemma}
\begin{proof}
We set $T \,=\, T_W^{(N)}$.
For (1), set $h_x \,=\, T^{-1}J_NQ_N^{-1}x$. Then
$
 J_N^*h_x \,=\, Q_NQ_N^{-1}x \,=\, x.
$
For every $h \in \mathcal{P}_N$ with $h(0) \,=\, x$, we can write $h \,=\, h_x+k$ where $J_N^*k \,=\, 0$. Since $Th_x \,=\, J_NQ_N^{-1}x$, we have $k^\dagger Th_x \,=\, 0$. Hence,
$$
 \int_\T h^\dagger Wh\,dm
 \,=\, h^\dagger Th
 \,=\, x^\dagger Q_N^{-1}x+k^\dagger Tk.
$$
Since $T$ is positive definite, the minimum is $x^\dagger Q_N^{-1}x$ and attained only when $k \,=\, 0$.

For (2), set $a \,=\, T^{-1}J_Ny$. By using Cauchy-Schwarz for the positive definite quadratic form defined by $T$, we have
$$
 |y^\dagger h(0)|^2
 \,=\, |a^\dagger Th|^2
 \,\leq\, (a^\dagger Ta)(h^\dagger Th)
 \,=\, (y^\dagger Q_Ny)\int_\T h^\dagger Wh\,dm.
$$
Since $y \,\neq\, 0$, we have $a \,\neq\, 0$. The equality holds at $h \,=\, a$, which proves (2).
\end{proof}

The matrix $T_W^{(N)}$ has size $2(N+1)\times 2(N+1)$. We call $N$ the approximation order. Define:
\begin{align}
 U_N &\,=\, \min_{\substack{h \in \mathcal P_N\\h(0) \,=\, \eone}}
             \int_\T h^\dagger Wh\dd m,\label{eq:upper_bound}\\
 L_N &\,=\, \sup_{0 \,\neq\, h \in \mathcal P_N}
        \frac{|\etwo^\dagger h(0)|^2}
             {\displaystyle\int_\T h^\dagger Wh\dd m}.
        \label{eq:lower_bound}
\end{align}

\begin{proposition}\label{prop:finite_toeplitz_bounds}
For $N \,\geq\, 0$,
$$
 L_N \,=\, \etwo^\dagger Q_N\etwo,\qquad
 U_N \,=\, \eone^\dagger Q_N^{-1}\eone\,.
$$
The sequence $(L_N)$ is nondecreasing and $(U_N)$ is nonincreasing.
The matrices $Q_N$ form a nondecreasing sequence in the Loewner order.
The bounds and limits are
$$
 L_N \,\leq\, \rho^2 \,\leq\, U_N,\qquad
 L_N \to \rho^2,\quad U_N \to \rho^2,
 \qquad Q_N \to Q\qquad(N \to \infty).
$$
\end{proposition}
\begin{proof}

The formulas for $U_N$ and $L_N$ follow from \eqref{eq:upper_bound}, \eqref{eq:lower_bound}, and Lemma~\ref{lem:finite_variational_formulas}, with $x \,=\, \eone$ and $y \,=\, \etwo$, respectively.

Since $\mathcal{P}_N \subset \mathcal{P}_{N+1} \subset H^2(\D,\ \C^2)$, by Lemma~\ref{lem:finite_variational_formulas}, for every $x,\ y \in \C^2$, we have
$$
  x^\dagger Q_N^{-1}x \,\geq\, x^\dagger Q_{N+1}^{-1}x \,\geq\, x^\dagger Q^{-1}x,
\quad
  y^\dagger Q_Ny \,\leq\, y^\dagger Q_{N+1}y \,\leq\, y^\dagger Qy .
$$
Therefore,
\begin{equation}\label{eq:matrix_monotonicity}
  Q_N \,\leq\, Q_{N+1} \,\leq\, Q\quad\text{and}\quad Q_N^{-1} \,\geq\, Q_{N+1}^{-1} \,\geq\, Q^{-1}.
\end{equation}
Taking $y \,=\, \etwo$ and $x \,=\, \eone$, and using $Q_{22} \,=\, (Q^{-1})_{11} \,=\, \rho^2$, we obtain
$$
  L_N \,\leq\, L_{N+1} \,\leq\, \rho^2 \,\leq\, U_{N+1} \,\leq\, U_N .
$$
This proves that $L_N \,\leq\, \rho^2 \,\leq\, U_N$. Moreover, $(L_N)$ is nondecreasing sequence and $(U_N)$ is nonincreasing sequence.

Let $y \,\neq\, 0$ and set $g \,=\, T_W^{-1}E_0^*y \in H^2(\D,\ \C^2)$. By the Cauchy-Schwarz argument in the proof of Lemma~\ref{lem:finite_variational_formulas}, $g$ maximises the quotient over $H^2(\D,\ \C^2)$. Its Fourier truncation $g_N \,=\, \sum_{k \,=\, 0}^N g_k\lambda^k \in \mathcal{P}_N$ satisfies $g_N(0) \,=\, g(0)$ and
$$
|y^\dagger g_N(0)|^2 \,=\, |y^\dagger g(0)|^2 \,=\, (y^\dagger Qy)^2 \,>\, 0.
$$
In particular, $g_N \,\neq\, 0$. Parseval's theorem \cite[Section~4.26]{Rudin1987} gives
$$
 \|g-g_N\|^2 = \sum_{k>N}\|g_k\|^2 \longrightarrow 0
 \qquad (N\to\infty).
$$
Since $\|T_W\| \,\leq\, M_+^2$, we have
  $$
    \big|\langle T_Wg_N,\ g_N\rangle-\langle T_Wg,\ g\rangle\big|
    \,\leq\, \|T_W\|\big(\|g_N\|+\|g\|\big)\|g_N-g\| \,\leq\, 2M_+^2\|g\|\,\|g_N-g\| \longrightarrow 0
  $$
  and $\langle T_Wg,\ g\rangle \,=\, y^\dagger Qy \,>\, 0$. Therefore, from Lemma \ref{lem:finite_variational_formulas} and \eqref{eq:matrix_monotonicity},
 $$
    \frac{|y^\dagger g_N(0)|^2}{\langle T_Wg_N,\ g_N\rangle} \,\leq\, y^\dagger Q_Ny \,\leq\, y^\dagger Qy .
  $$
Hence $y^\dagger Q_Ny \to y^\dagger Qy$ for every $y \in \C^2$. By polarization, we have $Q_N \to Q$.

Since $Q$ is invertible and inversion is continuous,
$Q_N^{-1} \to Q^{-1}$. By \eqref{eq:matrix_monotonicity}, the sequence $(Q_N^{-1})$ is
nonincreasing in the Loewner order. From the entries of $Q_N$ and $Q_N^{-1}$, we obtain
$$
  L_N \,=\, (Q_N)_{22} \to Q_{22} \,=\, \rho^2\quad\text{and}\quad U_N \,=\, (Q_N^{-1})_{11} \to (Q^{-1})_{11} \,=\, \rho^2 .
$$
This completes the proof.
\end{proof}

The convergence argument is the finite-section method for a coercive
Toeplitz operator; see \cite{WienerMasani1958,BoettcherSilbermann1999,GRS2010}.

\begin{corollary}\label{cor:relative_error}
\mbox{}
\begin{enumerate}
\item For every integer $N \,\geq\, 0$,
 $$
 U_N \,=\, \frac{L_N}{\det Q_N}\quad\text{and}\quad
 \frac{U_N-L_N}{L_N} \,=\, \frac{1}{\det Q_N}-1.
$$
\item The sequence $(\det Q_N)_{N=0}^{\infty}$ is nondecreasing, with range in $(0,1]$, and converges to $1$.
\item Fix $\delta \,>\, 0$. For every integer $N \,\geq\, 0$ satisfying $\det Q_N \,\geq\, (1+\delta)^{-1}$,
\begin{equation}\label{eq:relative_bounds}
 \frac{\rho^2}{1+\delta} \,\leq\, L_N \,\leq\, \rho^2
 \,\leq\, U_N \,\leq\, (1+\delta)\rho^2.
 \end{equation}
\end{enumerate}
 
\end{corollary}
\begin{proof}
For a $2\times 2$ matrix, we know that
$(Q_N^{-1})_{11} \,=\, (Q_N)_{22}/\det Q_N$. Hence $U_N \,=\, \dfrac{L_N}{\det Q_N}$.
For any positive definite matrices $A \,\leq\, B$, the eigenvalues of $B^{-1/2}AB^{-1/2}$ are in $(0,\ 1]$. Thus $\det A \,\leq\, \det B$, so the determinant is nondecreasing in the Loewner order. Since $(Q_N)$ is nondecreasing and $Q_N \to Q$ with $\det Q=1$, $(\det Q_N)$ is positive and nondecreasing with limit one. The inequality \eqref{eq:relative_bounds} concludes from the condition $\det Q_N \,\geq\, (1+\delta)^{-1}$ and $U_N \,=\, \dfrac{L_N}{\det Q_N}$.
\end{proof}
\smallskip

\begin{proof}[Proof of Theorem~\ref{thm:metric-intro}]
From Proposition~\ref{prop:toeplitz}, we have
$\rho^2\,=\,\langle T_W^{-1}\etwo,\ \etwo\rangle\,=\,\mathcal R$. For a smooth initial loop, substitution into the metric formula \eqref{eq:metric} gives
$$ds^2 \,=\, \frac4{H^2}|q|^2\mathcal R^2|dz|^2.$$
By Lemma~\ref{lem:finite_variational_formulas}, the variational bounds in \eqref{eq:upper_bound} and \eqref{eq:lower_bound} are
$$U_N \,=\, (Q_N^{-1})_{11}\quad\text{and}\quad L_N\,=\,(Q_N)_{22}.$$
Now by Proposition~\ref{prop:finite_toeplitz_bounds}, we have
$$L_N \,\leq\, L_{N+1} \,\leq\, \mathcal R \,\leq\, U_{N+1} \,\leq\, U_N,$$
and $L_N\to\mathcal{R}$ and $U_N\to\mathcal{R}$. This proves the monotonicity, both upper and lower bounds, and limits as in the theorem.

Since $Q\,=\,(B_0^\dagger B_0)^{-1}$ and $\det B_0\,=\,1$, we have $\det Q\,=\,1$. Also, the inequality $0\,<\,Q_N\,\leq\,Q_{N+1}\,\leq\,Q$ and $Q_N\to Q$ implies
$$
0\,<\,\det Q_N\,\leq\,\det Q_{N+1}\,\leq\,1\quad\text{and}\quad\det Q_N\longrightarrow 1.
$$
Finally, the inverse formula for a $2\times2$ matrix gives
$$
U_N \,=\, (Q_N^{-1})_{11}\,=\,\frac{(Q_N)_{22}}{\det Q_N}\,=\,\frac{L_N}{\det Q_N}.
$$
Since $L_N\,>\,0$,
$$\frac{U_N-L_N}{L_N}\,=\,\frac1{\det Q_N}-1.$$
This proves all the statements of Theorem~\ref{thm:metric-intro}.
\end{proof}

\begin{proof}[Proof of Corollary~\ref{cor:adaptive}]
From the unitary monodromy assumption, we know that $W_{\tau z} \,=\, W_z$. Hence the coefficients of $W_z$ is single-valued on $D_\varepsilon^*$. Hence $T_{W_z}^{(N)}$ and $Q_N(z)$ are single-valued on $D_\varepsilon^*$.
For fixed $k$ and $z_0 \in D_\varepsilon^*$, we have
$$\|W_k(z)-W_k(z_0)\|\,\leq\, \|W_z-W_{z_0}\|_{L^\infty(\mathbb T)}.
$$
Thus, $T_{W_z}^{(N)}$ depends continuously on $z$. Also, $T_{W_z}^{(N)}$ is positive definite at every point and its inversion is continuous. Consequently, $Q_N(z)$ and $\det Q_N(z)$ are also continuous.

By Theorem~\ref{thm:metric-intro}, we obtained $\det Q_N(z) \to 1$. Therefore,  $\det Q_N(z) \,>\, (1+\delta)^{-1}$ for some $N$. Since $\det Q_N(z)$ is nondecreasing in $N$, every larger order also meets the threshold. The set of admissible orders is therefore infinite, and its least element $N_\delta(z)$ is finite.
To prove local boundedness, fix $z_0 \in D_\varepsilon^*$ and choose $N_0$ such that
$$
 \det Q_{N_0}(z_0) \,>\, (1+\delta)^{-1}.
$$
Since $\det Q_N$ is continuous, there is a neighbourhood $V$ of $z_0$ on which $\det Q_{N_0}(z) \,>\, (1+\delta)^{-1}$. Hence $N_\delta(z) \,\leq\, N_0$ for every $z \in V$.

Finally, apply Corollary~\ref{cor:relative_error} pointwise with $N \,=\, N_\delta(z)$. Since $\rho^2 \,=\, \mathcal R$, inequality~\eqref{eq:relative_bounds} is precisely \eqref{eq:adaptive-sandwich}.
\end{proof}

\section{Examples of Complete and incomplete ends}
\label{sec:complete}

In this section, we discuss examples of surfaces where complete and incomplete ends can be checked by using the finite bounds of the Iwasawa metric factor. In Subsection~\ref{ss:complete}, we treat complete ends, the
cylinder, where everything is explicit. Although the ends of the cylinder are known to be complete, this example shows that the bounds in Theorem~\ref{thm:metric-intro} also recover the completeness of the ends. We then extend this to perturbations of the cylinder and show that their ends are also complete. In Subsection~\ref{sec:incomplete-example}, we treat an end with an essential singularity, and using the upper bound along a single curve, we show that it is incomplete.

\subsection{Complete ends: the cylinder and its perturbations}\label{ss:complete}
 
We first consider the cylindrical member of the Delaunay family. Its
residue is
\begin{equation}\label{eq:cyl_residue_Acyl}
 A(\lambda) \,=\, A_{\cyl}(\lambda) \,=\, \frac14
 \begin{pmatrix}0&1+\lambda^{-1}\\1+\lambda&0\end{pmatrix},\qquad
 \Phi_{\cyl}(z,\ \lambda) \,=\, \exp((\log z)A(\lambda))\,.
\end{equation}
This is the case of equal residue parameters $1/4$ in the standard
Delaunay data \cite[Section~1.7]{Raujouan2020}.
For the cylinder, we put
$r \,=\, |z| \,<\, 1$, $x \,=\, \log r$, and
$$
 C(\lambda) \,=\, \begin{pmatrix}0&1\\\lambda&0\end{pmatrix}\,.
$$
The standard factorisation gives
\begin{equation}\label{eq:cylinder-symbol}
 W_{\cyl} \,=\, e^{2xA} \,=\, B_{\cyl}^\dagger B_{\cyl},\qquad
 B_{\cyl} \,=\, \exp\left(\frac x2 C\right),\qquad
 B_{\cyl}(0) \,=\, \begin{pmatrix}1&x/2\\0&1\end{pmatrix}\,.
\end{equation}
Consequently,
$$
 q_{\cyl} \,=\, \frac1{4z},\qquad
 \mathcal R_{\cyl} \,=\, 1,\qquad
 \dd s_{\cyl}^2 \,=\, \frac1{4H^2}\frac{|\dd z|^2}{|z|^2}\,.
$$
Therefore, the end $z \,=\, 0$ is complete. 

We now show that an order proportional to $|\log|z||$ is enough to prove the complete end by using the lower bound of $\rho^2 \,=\, \mathcal R_{\cyl}$, which is discussed in the following;
\begin{theorem}
\label{thm:cylinder-adaptive}
Let $s \,=\, \tfrac12|\log r|$ and $N \,\geq\, 1$. Define
$
 a_N(s) \,=\, e^{2s}\dfrac{s^{2N+1}}{(2N+1)!}\,.
$
Then
\begin{equation}\label{eq:cylinder-finite-bounds}
 \frac1{1+a_N(s)^2} \,\leq\, L_N^{\cyl}(r) \,\leq\, 1
 \,\leq\, U_N^{\cyl}(r) \,\leq\, 1+a_N(s)^2\,.
\end{equation}
For $0 \,<\, \omega \,<\, 1$, the explicit choice
\begin{equation}\label{eq:cylinder-order}
 N_\omega(r) \,=\, \max\left\{1,\,
 \left\lceil\mathrm e|\log r| + \frac{1}{2}\log\frac{1}{\omega}\right\rceil
 \right\}\,.
\end{equation}
satisfies $a_{N_\omega(r)}(s) \,\leq\, \omega$. Consequently,
\begin{equation}\label{eq:cylinder-adaptive-density}
 |q_{\cyl}(z)|L_{N_\omega(|z|)}^{\cyl}(z)
 \,\geq\, \frac1{4(1+\omega^2)|z|},
\end{equation}
so, the end $z \,=\, 0$ is complete.
\end{theorem}
\begin{proof}
On $\T$ the matrix $C$ in \eqref{eq:cylinder-symbol} has norm one.
Its powers satisfy $C^{2j} \,=\, \lambda^jI$ and
$C^{2j+1} \,=\, \lambda^jC$.
We define
$$ P^{\mathrm{exp}}_N(\lambda) \,=\,
 \sum_{k \,=\, 0}^{2N}\frac{s^kC(\lambda)^k}{k!}
$$
which is a matrix polynomial of degree at most $N$.
Since $(m+j)! \,\geq\, m!j!$,
\begin{align*}
 \|e^{sC}-P^{\mathrm{exp}}_N\|_{L^\infty(\T)}
 \,\leq\, \sum_{k \,=\, 2N+1}^\infty\frac{s^k}{k!} \,\leq\, \frac{s^{2N+1}}{(2N+1)!}\sum_{j \,=\, 0}^\infty \frac{(2N+1)!s^{j}}{(2N+1+j)!}
 \,\leq\, e^s\frac{s^{2N+1}}{(2N+1)!}
\end{align*}
and since $B_{\cyl} \,=\, e^{-sC}$,
$$
\|B_{\cyl}P^{\mathrm{exp}}_N-I\|_{L^\infty(\T)} \,=\, \|B_{\cyl}(P^{\mathrm{exp}}_N-e^{sC})\|_{L^\infty(\T)}
 \,\leq\, a_N(s)\,.
$$
At $\lambda \,=\, 0,$ $P_N^\mathrm{exp} (0) \,=\, B_{\cyl}(0)^{-1} \,=$   $\begin{psmallmatrix}1&s\\0&1\end{psmallmatrix}$. Therefore, the analytic matrix $B_{\cyl}P^{\mathrm{exp}}_N-I$ has zero constant
coefficient. Thus $B_\cyl h_j-\mathbf e_j$ is orthogonal to $\mathbf e_j$ for $h_j=P_N^{\mathrm{exp}}\mathbf e_j$ and $j=1,2$. Hence
$$
 \int_\mathbb T h_j^\dagger W_\cyl h_j\dd m \,=\, \int_\T\|B_{\cyl}P^{\mathrm{exp}}_N\mathbf e_j\|^2\dd m
 \,\leq\, 1+a_N(s)^2.
$$
Since $h_1(0) \,=\, e_1$,
$$
U_N^\cyl \,\leq\, \int_\mathbb T h_1^\dagger W_\cyl h_1\dd m \,\leq\, 1+a_N(s)^2
$$
and since $e_2^\dagger h_2(0) \,=\, 1$ and $h_2 \,\neq\, 0$,
$$
L_N^\cyl \,\geq\, \frac{|\etwo^\dagger h_2(0)|^2}
             {\displaystyle\int_\T h_2^\dagger W_\cyl h_2\dd m} \,\geq\, \frac{1}{1+a_N(s)^2}.
$$
Therefore,
\eqref{eq:cylinder-finite-bounds} holds, as  $\mathcal{R}_\cyl \,=\, 1$. 

We set $m \,=\, 2N+1$. The elementary bound
$m! \,\geq\, (m/\mathrm e)^m$ gives
$$
 a_N(s) \,\leq\, e^{2s}\left(\frac{\mathrm e s}{m}\right)^m\,.
$$
If $m \,\geq\, 4\mathrm e s$, then
$2s \,\leq\, m/(2\mathrm e)$ and $\frac{es}{m} \,\leq\, \frac{1}{4}$. Therefore,
$$
 a_N(s) \,\leq\, \exp \bigg[\frac{m}{2e}\bigg]4^{-m} \,=\,
 \exp\left[-\left(\log4-\frac1{2\mathrm e}\right)m\right]
 \,\leq\, e^{-m}.
$$
For $N \,=\, N_\omega(r)$, the order in \eqref{eq:cylinder-order} ensures both
$m \,\geq\, 4\mathrm e s$ and $m \,\geq\, \log(1/\omega)$. These two
inequalities give $a_{N_\omega(r)}(s) \,\leq\, \omega$. The case
$s \,=\, 0$ is immediate.
Equation~\eqref{eq:cylinder-adaptive-density} follows from
$q_{\cyl} \,=\, 1/(4z)$, and its radial lower bound has infinite integral
along every curve approach to $z \,=\, 0$. Therefore, the end $z \,=\, 0$ is complete.
\end{proof}

The geometric asymptotics of perturbed Delaunay frames, including
convergence of their positive factors relative to a Delaunay frame after a fixed positive gauge and of the corresponding metric ratios to one, are proved in
\cite{KRS2008}. The
following theorem gives uniform finite Toeplitz bounds for perturbations of the cylinder.

\begin{theorem}\label{thm:perturbed-cylinder}
    Let $0 \,<\, r_0 \,<\, 1$, $C_0 \,>\, 0$, $\alpha \,>\, 0$, and let
$$
  \eta \,=\, \Big(\frac{A(\lambda)}{z}+\Xi(z,\ \lambda)\Big)dz\qquad\text{on }0 \,<\, |z| \,\leq\, r_0,
$$
where $\Xi$ is holomorphic in $z$, keeps $\eta$ in the form \eqref{eq:potential-intro}, and satisfies
\begin{equation}\label{eq:Xi}
  \|\Xi(z,\ \lambda)\| \,\leq\, C_0|z|^\alpha\qquad(\lambda \in \T).
\end{equation}
Let $\Phi$ be an integrated frame of $\eta$ with unitary monodromy, satisfying
Assumption~\ref{ass:dpw-data} and let $\Psi \,=\, \Phi_\cyl \,=\, \exp\big((\log z)A\big)$ be the cylinder frame. Put $E \,=\, \Phi\Psi^{-1}$ on the same universal cover,
$$
  K_0 \,=\, \sup\big\{\max(\|E\|,\ \|E^{-1}\|) : z \,=\, r_0e^{i\varphi},\ \varphi \in [0,\ 2\pi],\ \lambda \in \T\big\},\qquad
  K \,=\, K_0\exp\Big(\frac{C_0r_0^\alpha}{\alpha}\Big).
$$
Then for all $z$ with $0 \,<\, |z| \,=\, r \,\leq\, r_0$;
\begin{enumerate}
\item for all $\lambda \in \T$ \begin{equation}\label{eq:perturbation-K}
\|E(z,\ \lambda)\| \,\leq\, K, \quad \|E(z,\ \lambda)^{-1}\| \,\leq\, K ;\end{equation}
\item for every fixed $0 \,<\, \omega \,<\, 1$, with $N_\omega$ from
\eqref{eq:cylinder-order}, \begin{equation}\label{eq:perturbation-enclosure}
  \frac{K^{-2}}{1+\omega^2} \,\leq\, L^\Phi_{N_\omega(r)}(z) \,\leq\, \mathcal R^\Phi(z) \,\leq\, U^\Phi_{N_\omega(r)}(z) \,\leq\, K^2(1+\omega^2);
  \end{equation}
\item $|q_\Phi(z)-\frac1{4z}| \,\leq\, C_0r^\alpha$; if moreover $C_0r_0^{\alpha+1} \,\leq\, \frac18$, then
  \begin{equation}\label{eq:perturbed-q-bounds}
    \frac{1}{8r} \,\leq\, |q_\Phi(z)| \,\leq\, \frac{3}{8r};
  \end{equation}
\item under the condition in \textup{(3)},
  \begin{equation}\label{eq:perturbation-density}
    |q_\Phi(z)|\,L^\Phi_{N_\omega(r)}(z) \,\geq\, \frac{1}{8K^2(1+\omega^2)\,|z|},
  \end{equation}
  and, if the initial loop $\Phi_*$ is smooth on $\T$, the immersion descends and the end is complete.
\end{enumerate}
\end{theorem}

\begin{proof}
We rewrite
$$
  A \,=\, \frac{c(\theta)}{2}\,J(\theta),\quad\text{where  } c(\theta) \,=\, \cos(\theta/2),\quad
  J(\theta) \,=\, \begin{pmatrix}0&e^{-i\theta/2}\\ e^{i\theta/2}&0\end{pmatrix}.
$$
Hence
$W_\cyl \,=\, e^{2xA} \,=\, e^{x\,c(\theta)\,J(\theta)}$. 
Since $J$ is Hermitian and eigen values are $\pm1$, A is Hermitian and eigen values are $\pm c/2$ with $|c| \,\leq\, 1$.

Since $\Psi \,=\, e^{xA}e^{i\varphi A}$ and $e^{i\varphi A}$ is unitary,  $e^{xA}$ has norm
$e^{|x|\,|c|/2} \,\leq\, e^{|x|/2} \,=\, r^{-1/2}$. The same holds for $\Psi^{-1} \,=\, e^{-i\varphi A}e^{-xA}$. Thus
\begin{equation}\label{eq:cylinder-condition}
 \|\Psi(z,\ \lambda)\| \,\leq\, r^{-1/2}\quad\text{and}\quad
 \|\Psi(z,\ \lambda)^{-1}\| \,\leq\, r^{-1/2}.
\end{equation}
Since $d\Phi \,=\, \Phi\big(\frac{A}{z}+\Xi\big)dz$ and $d\Psi \,=\, \Psi\frac {A}{z}dz$, differentiating
$\Psi\Psi^{-1} \,=\, I$ with respect to $z$ gives 
$$
d(\Psi^{-1}) \,=\, -\Psi^{-1}d\Psi\Psi^{-1} \,=\, -\frac Az\Psi^{-1}dz.
$$
Therefore, we have
$$
  dE \,=\, d\Phi\Psi^{-1}+\Phi d(\Psi^{-1})
  \,=\, \Phi\Big(\frac Az+\Xi\Big)\Psi^{-1}dz-\Phi\frac Az\Psi^{-1}dz
  \,=\, \Phi\Xi\Psi^{-1}dz .
$$
Now $\Phi \,=\, E\Psi$ gives
\begin{equation}\label{eq:relative-ode}
  dE \,=\, E\,V\,dz,\quad\text{where  } V \,=\, \Psi\Xi\Psi^{-1}.
\end{equation}
Further,
$d(E^{-1}) \,=\, -E^{-1}\,dE\,E^{-1} \,=\, -V\,E^{-1}\,dz$.
By \eqref{eq:cylinder-condition} and \eqref{eq:Xi}, we obtain
$$
  \|V(z,\ \lambda)\| \,\leq\, \|\Psi\|\,\|\Xi\|\,\|\Psi^{-1}\| \,\leq\, r^{-1/2}\cdot C_0r^\alpha\cdot r^{-1/2}
  \,=\, C_0\,r^{\alpha-1}.
$$
On each lifted radial segment, we apply Gronwall's inequality
\cite[Lemma~2.7]{Teschl2012} to the integral inequalities for
$\|E\|$ and $\|E^{-1}\|$ obtained from their differential equations. This gives
$$
 \max\{\|E(z,\ \cdot)\|_\infty,\,
 \|E(z,\ \cdot)^{-1}\|_\infty\}
 \,\leq\, K_0\exp\left(\int_{|z|}^{r_0}C_0r^{\alpha-1}\dd r\right)
 \,\leq\, K\,.
$$
Now, the deck transformation
$$
 E(\tau z) \,=\, M_\Phi E(z)M_{\cyl}^{-1}\,.
$$
Since both monodromies are unitary on $\T$, the same norms are bounded
on every lift. This proves \eqref{eq:perturbation-K}.

For every vector $v$,
$K^{-1}\|\Psi v\| \,\leq\, \|\Phi v\|
\,\leq\, K\|\Psi v\|$.
Hence
$
 K^{-2}W_\Psi \,\leq\, W_\Phi \,\leq\, K^2W_\Psi\,.
$
Therefore, $$K^{-2}L_N^\Psi \,\leq\, L_N^\Phi \,\leq\, K^2L_N^\Psi \quad{  \rm and } \quad
 K^{-2}U_N^\Psi \,\leq\, U_N^\Phi \,\leq\, K^2U_N^\Psi.
 $$
Now,
\eqref{eq:cylinder-finite-bounds} give
\eqref{eq:perturbation-enclosure}.
The $\lambda^{-1}E_{12}$ coefficient of $\Xi$ has absolute value at
most $\|\Xi\|_\infty$, by its Fourier integral. Hence
$$
 \left|q_\Phi(z)-\frac1{4z}\right| \,\leq\, C_0|z|^\alpha\,.
$$
If $C_0r_0^{\alpha+1} \,\leq\, \frac18$, then for $r \,\leq\, r_0$, 
$C_0r^\alpha \,\leq\, \frac1{8r}$ which gives \eqref{eq:perturbed-q-bounds}. The lower bound in \eqref{eq:perturbed-q-bounds} combined with \eqref{eq:perturbation-enclosure}
proves \eqref{eq:perturbation-density}.
On $z=re^{it}$ the coefficient $i(A+z\Xi)$ tends uniformly to $iA$ as $r\to0$. The circle transports, all conjugate to $M_\Phi$, therefore tend to $e^{2\pi iA}$. Hence $M_\Phi(e^{i\theta})$ has eigenvalues $e^{\pm i\pi\cos(\theta/2)}$, and unitarity gives $\|M_\Phi(e^{i\theta})+I\|_{\op}=O(\theta^2)$, which implies both closing conditions.
For a smooth initial loop, the metric formula and this lower bound give infinite length to every locally absolutely continuous curve $\gamma$ with $|\gamma|\to 0$. Therefore, the end is complete.
\end{proof}

\subsection{An incomplete end with exact finite recovery}
\label{sec:incomplete-example}
The following example shows that exact recovery at a small approximation order can occur even when the potential has an essential singularity. For fix $a \,>\, 0$, we set
$$\eta \,=\, \lambda^{-1}v'(z)E_{12}\,dz\quad\text{and}\quad
 \Phi(z,\ \lambda) \,=\, I+\lambda^{-1}v(z)E_{12},$$

where $ v(z) \,=\, e^{a/z}$.
The frame is single-valued and solves $d\Phi \,=\, \Phi\eta$ with the prescribed initial value $\Phi(z_*)$. Since $q \,=\, v' \,=\, -az^{-2}e^{a/z} \,\neq\, 0$, the associated CMC immersion is unbranched on $D_\varepsilon^*$. A direct calculation gives
$$W \,=\, \begin{pmatrix}1&v\lambda^{-1}\\\overline v\lambda&d\end{pmatrix},
 \qquad Q_0 \,=\, \operatorname{diag}(1,\ d^{-1}),\quad\text{and}\quad
 Q_1 \,=\, \operatorname{diag}(d,\ d^{-1}),
$$
where $d \,=\, 1+|v|^2$.
From Theorem~\ref{thm:metric-intro}, we obtain
$L_0 \,=\, d^{-1}$ and $U_0 \,=\, 1$. Also, for $N \,\geq\, 1$,
 $L_N \,=\, U_N \,=\, \mathcal R \,=\, d^{-1}$.
Thus, the lower bound is exact at order zero. The two bounds first agree at order one and the metric is given by
$$ds^2 \,=\, \frac4{H^2}\frac{|dv|^2}{(1+|v|^2)^2}.$$
For $0 \,<\, r_0 \,<\, \varepsilon$, the upper bound of order zero on the negative real ray $z \,=\, -r$ gives
$$\int_0^{r_0}|q(-r)|U_0(-r)\,dr
 \,=\, \int_0^{r_0}ar^{-2}e^{-a/r}\,dr
 \,=\, e^{-a/r_0} \,<\, \infty.
$$
Hence the end is incomplete. Along the positive real ray, the upper integral of order zero diverges. At order one, 
$|q(r)|U_1(r) \,\leq\, ar^{-2}e^{-a/r}$, so the upper integral is finite. Thus both the approach curve and the approximation order can affect whether an upper bound detects incompleteness. The metric does not extend smoothly across the puncture, since its length conformal factor along $z \,=\, ir$ is $\Omega \,=\, a/(|H|r^2)$.



\medskip


\begin{thebibliography}{GRS10}
\raggedright

\bibitem[BS99]{BoettcherSilbermann1999}
A. B\"ottcher and B. Silbermann,
\emph{Introduction to Large Truncated Toeplitz Matrices},
Universitext, Springer, New York, 1999.
\href{https://doi.org/10.1007/978-1-4612-1426-7}
{doi:10.1007/978-1-4612-1426-7}.

\bibitem[DPW98]{DPW1998}
J. Dorfmeister, F. Pedit, and H. Wu,
\emph{Weierstrass type representation of harmonic maps into symmetric spaces},
Comm. Anal. Geom. \textbf{6} (1998), no.~4, 633--668.
\href{https://doi.org/10.4310/CAG.1998.v6.n4.a1}
{doi:10.4310/CAG.1998.v6.n4.a1}.

\bibitem[GRS10]{GRS2010}
K. Gr\"ochenig, Z. Rzeszotnik, and T. Strohmer,
\emph{Convergence analysis of the finite section method and Banach
algebras of matrices},
Integral Equations Operator Theory \textbf{67} (2010), no.~2, 183--202.
\href{https://doi.org/10.1007/s00020-010-1775-x}
{doi:10.1007/s00020-010-1775-x}.

\bibitem[HL58]{HelsonLowdenslager1958}
H. Helson and D. Lowdenslager,
\emph{Prediction theory and Fourier series in several variables},
Acta Math. \textbf{99} (1958), 165--202.
\href{https://doi.org/10.1007/BF02392425}{doi:10.1007/BF02392425}.

\bibitem[KRS08]{KRS2008}
M. Kilian, W. Rossman, and N. Schmitt,
\emph{Delaunay ends of constant mean curvature surfaces},
Compos. Math. \textbf{144} (2008), no.~1, 186--220.
\href{https://doi.org/10.1112/S0010437X07003119}
{doi:10.1112/S0010437X07003119}.

\bibitem[PS86]{PressleySegal1986}
A. Pressley and G. Segal,
\emph{Loop Groups}, Oxford Mathematical Monographs,
Clarendon Press, Oxford, 1986.

\bibitem[Rau20]{Raujouan2020}
T. Raujouan,
\emph{On Delaunay ends in the DPW method},
Indiana Univ. Math. J. \textbf{69} (2020), 2365--2393.
\href{https://arxiv.org/abs/1710.00768}{arXiv:1710.00768}.

\bibitem[Rud87]{Rudin1987}
W. Rudin,
\emph{Real and Complex Analysis}, 3rd ed.,
McGraw-Hill, New York, 1987.

\bibitem[Tes12]{Teschl2012}
G. Teschl,
\emph{Ordinary Differential Equations and Dynamical Systems},
Graduate Studies in Mathematics, vol.~140,
American Mathematical Society, Providence, RI, 2012.
\href{https://doi.org/10.1090/gsm/140}{doi:10.1090/gsm/140}.

\bibitem[Tra20]{Traizet2020}
M. Traizet,
\emph{Gluing Delaunay ends to minimal $n$-noids using the DPW method},
Math. Ann. \textbf{377} (2020), nos.~3--4, 1481--1508.
\href{https://doi.org/10.1007/s00208-020-02002-8}
{doi:10.1007/s00208-020-02002-8}.

\bibitem[WM57]{WienerMasani1957}
N. Wiener and P. Masani,
\emph{The prediction theory of multivariate stochastic processes.
I. The regularity condition},
Acta Math. \textbf{98} (1957), 111--150.
\href{https://doi.org/10.1007/BF02404472}{doi:10.1007/BF02404472}.

\bibitem[WM58]{WienerMasani1958}
N. Wiener and P. Masani,
\emph{The prediction theory of multivariate stochastic processes,
II. The linear predictor},
Acta Math. \textbf{99} (1958), 93--137. \href{https://doi.org/10.1007/BF02392423}{doi:10.1007/BF02392423}.


\end{thebibliography}
\end{document}